\documentclass[preprint]{elsarticle}
\usepackage{graphicx} 
\usepackage[T1]{fontenc}
\usepackage[utf8]{inputenc}
\usepackage[english]{babel}
\usepackage{amsmath,amssymb,amstext}
\usepackage{amsthm,amsfonts}
\usepackage{enumitem}
\usepackage[normalem]{ulem}
\usepackage{mathtools}
\usepackage{xcolor}
\usepackage{hyperref}
\usepackage{tikz}

\theoremstyle{plain}
\newtheorem{theorem}{Theorem}[section]
\newtheorem{prop}[theorem]{Proposition}
\newtheorem{lemma}[theorem]{Lemma}

\newtheorem{prob}{Problem}

\newcommand{\abs}[1]{\left| #1 \right|}

\newcommand{\QQ}{\mathbb{Q}}
\newcommand{\RR}{\mathbb{R}}

\newcommand{\ZZ}{\mathbb{Z}}

\newcommand{\eps}{\varepsilon}
\newcommand{\Gal}{\mathrm{Gal}}

\DeclareMathOperator{\Trace}{Tr}

\journal{Journal of Number Theory}
\begin{document}
	\begin{frontmatter}
		\title{On integers that are representable as the sum of three units}
		
		\author[1]{Carina Premstaller\corref{cor1}}
		\ead{carina.premstaller@plus.ac.at}
		
		\author[2]{Jan Vondru\v ska\fnref{fn2}}
		\ead{474275@mail.muni.cz}
		
		\author[1]{Volker Ziegler}
		\ead{volker.ziegler@plus.ac.at}
		
		\cortext[cor1]{Corresponding author}
		\fntext[fn2]{J.Vondruška was financially supported under Masaryk University's MUNI/A/1648/2025 program.}
		
		\affiliation[1]{organization={University of Salzburg},
		addressline={Hellbrunnerstrasse 34},
		postcode={5020},
		city={Salzburg},
		country={Austria}}
		
		\affiliation[2]{organization={Faculty of Science, Masaryk University},
			addressline={Kotlářská 2},
			postcode={611 37},
			city={Brno},
			country={Czech Republic}}

		\begin{abstract}
		Let $K$ be a given cubic number field such that $K/\QQ$ is Galois. Let $U_K$ be the group of units of $K$. Assume that $n\in \ZZ$ is representable as a sum of three units, that is $n=u_1+u_2+u_3$ for some $u_1,u_2,u_3\in U_K$. Then we show in this paper that either $|n|\leq C$, where $C$ is an effectively computable constant or $u_1,u_2$ and $u_3$ are algebraic conjugated, that is, $n=\Trace_{K/\QQ}(u)$ and $u_1, u_2$ and $u_3$ are the conjugates of $u$.
		\end{abstract}

		\begin{keyword}
			Unit equation 
			\MSC[2020]{11D61}
		\end{keyword}

	\end{frontmatter}
	

	\section{Introduction}
	
	In number theory it is a classical problem to determine all number fields $K$ such that there exist two units $\epsilon$ and $\delta$ with $\eps+\delta=1$. Such units are called exceptional and were first studied by Nagell \cite{Nagell:1969}. However, the more general question which integers can be represented as a sum of two units has been studied by several authors. Recently, Tinkov\'a et al. \cite{Tinkova:2026} solved the problem completely for cyclic cubic fields and complex cubic fields. For a good overview of existing results we also refer to \cite{Tinkova:2026}.  
	
	More generally we are interested in the following problem. Let $K$ be a given number field and $k\geq 2$ a fixed integer. We consider the set
	$$\mathcal N_K^{(k)}=\{n\in \ZZ\: :\: n=u_1+u_2+\dots+u_k, u_1,\dots,u_k\in U_K\},$$
	where $U_K = \ZZ_K^*$ is the unit group of the ring of integers of $K$
	and consider the following problem.
	
	\begin{prob}
		For a given number field $K$ and a given integer $k\geq 2$, determine the set $\mathcal N_K^{(k)}$.
	\end{prob}
	
	As mentioned above, the problem has been solved completely for $k=2$ and $K$ a cubic cyclic or complex cubic number field. In the case $k=2$ and $[K:\QQ]$ is odd Visser and the last author \cite{Visser:2026} give a method to completely determine the set $\mathcal N_K^{(k)}$ (see also \cite{Brindza:1990}).
	
	While there is a vast literature on the topic for $k=2$, the case $k\geq 3$ has been barely touched. However, we want to mention the general result due to Jarden and Narkiewicz \cite{jarden-narkiewicz} who proved that for a number field $K$ there is no natural number $k$ such that every element $\alpha$ of the ring of integers $\ZZ_K$ is a sum of at most $k$ units of $\ZZ_K$.
	
	In this paper, we consider the case that $k=3$ and that $K/\QQ$ is a cubic Galois extension. Our main theorem is the following.
	
	\begin{theorem}\label{th:main}
		Let $K$ be a given cubic number field such that $K/\QQ$ is Galois. Assume that $n \in \mathcal N_K^{(3)}$. Then there exists an effectively computable constant $C$ such that one of the following two statements holds:
		\begin{itemize}
			\item $|n|\leq C$ or
			\item there exists $u\in U_K$ such that $n=\Trace_{K/\QQ}(u)$.
		\end{itemize}
	\end{theorem}
	
	Since we assume that $K/\QQ$ is a cubic Galois extension we have that the Galois group $\Gal(K/\QQ)=\langle \sigma \rangle$ is cyclic. Given $\alpha \in K$ we write $\alpha^{(1)}=\alpha$, $\alpha^{(2)}=\sigma(\alpha)$ and  $\alpha^{(3)}=\sigma^2(\alpha)$. That is $\alpha^{(1)},\alpha^{(2)}$ and $\alpha^{(3)}$ are a complete set of algebraic conjugates of $\alpha$. In order to prove Theorem \ref{th:main} we consider the  unit equation
	\begin{equation}\label{problem}
		u_1+u_2+u_3=n
	\end{equation}
	with $n\in \ZZ$ and $u_1,u_2,u_3\in U_K$. By taking conjugates we obtain the system of equations
	\begin{equation}\label{eq:sys-units}
		u_1^{(i)}+u_2^{(i)}+u_3^{(i)}=n, \qquad i=1,2,3,
	\end{equation}
	which yields the system of unit equations
	\begin{align*}
		u_1^{(1)}+u_2^{(1)}+u_3^{(1)}-u_1^{(2)}-u_2^{(2)}-u_3^{(2)}&=0,\\
		u_1^{(1)}+u_2^{(1)}+u_3^{(1)}-u_1^{(3)}-u_2^{(3)}-u_3^{(3)}&=0,\\
		u_1^{(2)}+u_2^{(2)}+u_3^{(2)}-u_1^{(3)}-u_2^{(3)}-u_3^{(3)}&=0
	\end{align*}
	To solve this system of unit equations, we apply a method due to Bajpai and Bennett \cite{Bajpai:2024}, which is based on lower bounds for linear forms in logarithms. Therefore, in the next section we consider the result of Matveev \cite{matveev} on linear forms in logarithms and apply his results to prove the key lemma (Lemma \ref{lem-v3islarge}), which is a variant of \cite[Lemma 2.1]{Bajpai:2024} in Section \ref{sec:lemma}. In Section \ref{sec:vanishing} we deal with the case that any sub sum in the system of unit equations vanishes. In the final section, we will prove our main theorem, Theorem \ref{th:main}. 
	
	We look at the matrix 
	$$M = \begin{pmatrix}
		u_1^{(1)} & u_2^{(1)} & u_3^{(1)}\\
		u_1^{(2)} & u_2^{(2)} & u_3^{(2)}\\
		u_1^{(3)} & u_2^{(3)} &u_3^{(3)}
	\end{pmatrix}.$$
	In Section \ref{sec:lemma}, we prove a variant of \cite[Lemma 2.1]{Bajpai:2024}, which tells us that at least three units in each of the unit equations need to be ``large'', and thus five of the entries of $M$ are large.
	We also show that not all elements of one column can be large due to the product formula.\\
	In Section \ref{sec:vanishing} we deal with the case that any sub sum in the system of unit equations vanishes.\\
	In the final section, we will prove our main theorem, Theorem \ref{th:main}. 
	To do so, we look at different cases of what elements are large and
	show that in each situation, it is not possible that $u_1$, $u_2$ and $u_3$ are all ``large''.
	First we prove that in case that all elements of one row of $M$ are large, we get a contradiction.
	Next, we consider that two elements in the same column are large, without loss of generality we say it is $u_1^{(1)}$ and $u_1^{(2)}$.
	We then show that also in a second column, two elements must be large.
	These can be either $u_2^{(1)}$ and $u_2^{(2)}$ (i.e. a "$2\times 2$-block") or $u_2^{(1)}$ and $u_2^{(3)}$.
	In the latter case, we eliminate all embeddings of $u_1$, thus we get a system of three equations and six units.
	In this system, we consider again what units can be large, which can be broken down into two more cases.
	After resolving these cases, we have proven Theorem \ref{th:main}.

	
	For the rest of the paper we will denote by $C,C_1,C_2,\dots$ effectively computable constants depending only on the number field $K$.
	
	\section{Lower bounds for linear forms in logarithms}
	
	First, we introduce the notion of absolute logarithmic Weil height. That is, let $\alpha\in \bar \QQ^*$ be a non-zero algebraic number and assume that
	$$a\left(x-\alpha^{(1)}\right)\cdots\left(x-\alpha^{(d)}\right)\in \ZZ[X]$$
	is its minimal polynomial. We define the absolute logarithmic Weil height by
	$$h(\alpha)=\frac 1d\left(\log |a|+\sum_{i=1}^d \max\{0,\log|\alpha^{(i)}|\} \right).$$
	
	Throughout this paper, whenever we talk about the height of an algebraic number, unless specified otherwise, we mean the logarithmic Weil height. From \cite[Chapter 3.2]{waldschmidt-dioph-approx} we get some properties for the height.
	\begin{lemma} [Properties of the height]
		\label{lem-height}
		Let $r,s \in \ZZ$ and let $\alpha,\beta,\alpha_1,\dots,\alpha_n$ be non-zero algebraic numbers. Then
		\begin{enumerate} [label = (\alph*)]
			\item $ h(\alpha_1+\dots + \alpha_n) \leq h(\alpha_1) +\dots+ h(\alpha_n)+\log n ,$
			\item $ h(\alpha \beta) \leq h(\alpha) + h(\beta) ,$
			\item $ h(\alpha^{\frac rs}) = \abs{\frac rs} h(\alpha),$
			\item $h(\frac rs) = \max \left\{ \log |r|, \log |s| \right\}, $
			\item $ h(\alpha) = 0$ if and only if $\alpha$ is a root of unity.
		\end{enumerate}
	\end{lemma}
	
	In view of the results of Matveev \cite{matveev} we define the modified logarithmic Weil height as
	$$h_m(\alpha) = \max \left\{h(\alpha), 
	\frac{|\log \alpha |}{d}, \frac1d \right\},$$
	where $d=[\QQ(\alpha):\QQ]$ and $\log$ denotes the principal branch of the complex logarithm.
	Let us state the following result regarding the modified height  which will be used later:
	
	\begin{lemma}\label{lem:mod-height}
		Let $K$ be a number field with $[K:\QQ]=d$ and assume that $\alpha\in K\setminus\{0\}$. Then we have
		$$h_m(\alpha) \leq 2(\pi+1) \max\{1,h(\alpha)\}.$$
	\end{lemma}
	
	\begin{proof}
		The inequality follows from the observation that 
		\begin{align*}
			\frac{\abs{\log \alpha}}{d} &\leq \frac{\sum_{i=1}^d \abs{\log \alpha^{(i)}}}{d}
			\leq \frac{2 \left(\sum_{i=1}^d\max\left\{0, \log\abs{\alpha^{(i)}} \right\} + \pi\right)}{d}\\
			&\leq 2 h(\alpha) + 2\pi < 2 (\pi+1) \max\{1,h(\alpha)\}
		\end{align*}
		where we use the fact that
		$$\sum_{i=1}^d \log\abs{\alpha^{(i)}} = 0,$$
		thus 
		$$ \sum_{i=1}^d \abs{\log\abs{\alpha^{(i)}} }= 2 \sum_{i=1}^d\max\left\{0, \log\abs{\alpha^{(i)}} \right\}.$$
		Further we have $\frac 1d < \pi$ and $h(\alpha)\leq \max\{1,h(\alpha)\}$, thus the lemma holds.
	\end{proof}
	
	Let us state the following lower bound for linear forms in logarithms due to Matveev \cite{matveev}.
	
	\begin{theorem} [Matveev]\label{theo-matveev}
		Let $\alpha_1,\dots,\alpha_n \in K$ be non-zero and 
		$b_1,\dots,b_n \in \ZZ$ be such that 
		$$ \Lambda = \abs{b_1 \log \alpha_1 + \dots b_n \log \alpha_n} \neq 0.$$
		Let $\chi = 1$ if $K \subseteq \RR$ and $\chi = 2$ else.
		Let $B = \max \left\{\abs{b_1}, \dots, \abs{b_n}\right\}$ 
		Further, for $i =1,\dots, n$ choose $$ A_i \geq h_m (\alpha_i). $$
		Then we have
		$$ \log |\Lambda| >
		- C(n) d^{n+2} \log (ed) \log (eB) A_1 \dots A_n,$$
		where 
		$$ C(n) = C(n,\chi) = 
		\min \left\{ \frac{1}{\chi} \left( \frac 12 en \right)^{\chi}
		30^{n+3}n^{3.5},
		2^{6n + 20} \right\}. $$
	\end{theorem}
	
	\section{Some results on unit equations}\label{sec:lemma}
	
	This section is devoted to prove a variant of \cite[Lemma 2.1]{Bajpai:2024}.
	In view of our main theorem we consider the following situation. 
	Let $K$ be a cubic number field such that $K/\QQ$ is a Galois extension, hence $K$ is totally real.
	
	Let $\eps,\delta$ by a fixed fundamental system of units of $K$, without loss of generality we assume that $\eps,\delta >1$.  Then we can write
	$$u=\pm \eps^{x}\delta^{y}$$
	for any unit $u\in U_K$. The next lemma establishes a relation between the height of $u$ and the maximum of the exponents $x$ and $y$.

	\begin{lemma}\label{lem:height-ieq}
		For a unit $u=\pm \eps^{x}\delta^{y}\in U_K$ we write $X=\max\{|x|,|y|\}$. Then 
		we have constants $C_1$ and $C_2$ such that $C_1 X< h(u) <C_2 X$.
	\end{lemma}
	
	\begin{proof}
		Since 
		$$h(u)=h(\eps^{x}\delta^{y})\leq xh(\eps)+yh(\delta)\leq X\max\{h(\delta),h(\eps)\}$$
		we obtain $h(u)<C_2X$.
		
		For the other inequality we consider the system of linear equations
		\begin{align*}
			\log|u^{(1)}|&=x\log |\eps^{(1)}|+y \log |\delta^{(1)}|\\
			\log|u^{(2)}|&=x\log |\eps^{(2)}|+y \log |\delta^{(2)}|
		\end{align*}
		Solving this linear equation by Cramer's rule for $x$ and $y$
		we obtain
		\begin{align*}
			x=\frac{\log|u^{(1)}|\log|\delta^{(2)}|-\log|u^{(2)}|\log|\delta^{(1)}|}{R}\\
			y=\frac{\log|u^{(2)}|\log|\eps^{(1)}|-\log|u^{(1)}|\log|\eps^{(2)}|}{R},
		\end{align*}
		where 
		$$R=\det\left(\begin{array}{cc} \log|\eps^{(1)}| & \log|\delta^{(1)}|\\
			\log|\eps^{(2)}| & \log|\delta^{(2)}|\end{array}\right)$$
		is the regulator of $K$. 
		Since $\log|u^{(3)}|=- \log|u^{(1)}| -\log|u^{(2)}|$
		we obtain
		$$X\leq C_{3}\max_{j=1,2,3}\{\log|u^{(j)}|\},$$
		which yields $C_{1}X < h(u)$.
	\end{proof}
	
	We now establish a lemma that will help us prove the main result of this section. 
	The method follows the approach in \cite{Bajpai:2024}.
	
	\begin{lemma}\label{lem:two-units}
		Let $v_1,v_2 \in U_K$.
		Let us write 
		$v_i= \pm \eps^{x_i} \delta^{y_i}$ for each $i=1,2$,
		$X=\max\{|x_1|,|x_2|,|y_1|,|y_2|\}$ and
		$V = \max\{h(v_1),h(v_2)\}.$
		Let $a_1,a_2 \in K$ and $A\in \RR$ such that 
		$$
		\max\{1,h(a_1), h(a_2)\} \leq  A.
		$$ 
		If $a_1v_1+a_2v_2\neq 0$, then we have 
		$$\abs{a_1 v_1 + a_2 v_2} > |v_1| \cdot \exp (- C_6 \log (V) \cdot A).$$
	\end{lemma}
	
	\begin{proof}
		Without loss of generality, we can assume that $\abs{v_1} \geq \abs{v_2}$.
		Further, we can assume that 
		$$ \abs{\frac{a_2v_2+a_1v_1}{a_1v_1}} < \frac 13,$$
		as otherwise we have the lower bound
		$$\abs{a_1v_1+a_2v_2} > \frac{\abs{v_1}}{3} \exp(-3 h(a_1)).$$
		Now we write
		\begin{align*}
			\abs{\frac{a_2v_2+a_1v_1}{a_1v_1}} &= \abs{-\frac{a_2v_2}{a_1v_1} - 1}\\
			&= \abs{\pm\frac{a_2}{a_1} \eps^{x_2-x_1} \delta^{y_2-y_1}  - 1}
		\end{align*}
		for some appropriate choice of sign. Since $K$ is totally real and $\abs{-\frac{a_2v_2}{a_1v_1}-1} < \frac 13$, 
		we have $-\frac{a_2v_2}{a_1v_1} = \abs{\frac{a_2v_2}{a_1v_1}} $.
		
		For $x\in\RR$, we know that $\abs{\log x} < 2|x-1|$ if $|x-1|< \frac 12$. 
		Since we assume that $\eps, \delta > 0$, we get
		\begin{equation}
			\label{eq-Lambda-upper-bound}
			|\Lambda| = \abs{(x_2-x_1) \log{\eps} + (y_2-y_1) \log {\delta}
				+ \log \abs{\frac{a_2}{a_1}}}
			< 2 \abs{\frac{a_2v_2+a_1v_1}{a_1v_1}}.
		\end{equation}
		
		On the other hand, we can apply Theorem \ref{theo-matveev} with $n=3$ and $d=3$ to the linear form 
		$$\Lambda = (x_2-x_1) \log{\eps} + (y_2-y_1) \log {\delta}
		+ \log \abs{\frac{a_2}{a_1}}.$$
		
		Looking at Theorem \ref{theo-matveev}, we note that we can set
		$$B = 2\cdot X = 2 \cdot \max\{|x_1|,|x_2|,|y_1|,|y_2|\}.$$ 
		Since the heights of the fundamental units depend only on the
		number field $K$ and since we can use Lemma \ref{lem:mod-height} to get
		$h_m\left(\frac{a_2}{a_1}\right) \leq  2(\pi+1) \cdot 2A,$ we get the lower bound 
		$$\log|\Lambda| > -C_4 \log (eX) A,$$
		where $C_4$ depends only on $K$.
		
		Additionally, we note that $|a_1| < \exp(d \cdot h(a_1)) < e^{dA}$, 
		and the same holds for $|a_1|^{-1}$, thus $e^{-dA} < |a_1| < e^{dA}.$
		
		We combine this with Lemma \ref{lem:height-ieq} and Inequality \eqref{eq-Lambda-upper-bound} and get
		\begin{align*}
			|a_1 v_1 + a_2 v_2| &> |a_1 v_1| \cdot \exp\left(-C_5 \log (V) A \right)\\
			&> |v_1| \cdot \exp\left(-C_5 \log (V) A - dA\right)\\
			&= |v_1| \cdot \exp \left(- C_6 \log(V) A\right).
		\end{align*}		
	\end{proof}
	
	Now, we come to the main result of this section.
	
	\begin{lemma}\label{lem-v3islarge}
		For some integer $m\geq 3$ let $v_1,\dots,v_m \in U_K$ be ordered such that 
		$$|v_1| \geq |v_2| \geq\dots\geq |v_m|.$$
		Furthermore, let $a_1,\dots, a_m\in K$ and assume that
		$$\max_{i=1,\dots,m}\{1,h(a_i)\} \leq A$$ 
		for some bound $A$. Assume that
		$$a_1 v_1 + a_2v_2 + \dots + a_m v_m = 0,$$
		such that the sub sum $a_1v_1+a_2v_2$ does not vanish. 
		Then there exists an effectively computable constant $C_7$ depending only on $m$ and the field $K$ such that
		$$\abs{v_3}\geq \abs{v_1}\cdot\exp(-C_7 \log(V)\cdot A)$$
		or equivalently
		$$ \log |v_3| \geq \log |v_1| - C_7 A\log(V)$$
		where $V=\max_{i=1,\dots,m}\{h(v_i)\}$.
	\end{lemma}
	
	\begin{proof}
		Let 
		$$a^* = \max\left\{\abs{a_1}, \dots \abs{a_m}, 
		\abs{a_1}^{-1},\dots,\abs{a_m}^{-1}\right\}.$$
		Similar as in the proof of Lemma \ref{lem:two-units} we deduce that $e^{-dA} < a^* < e^{dA}$.
		Since the $v_i$ are ordered in decreasing order, we deduce that
		$$ a^*|v_3| \cdot (m-2) > \abs{a_1 v_1 + a_2 v_2}.$$
		
		Now, we apply Lemma \ref{lem:two-units} and we get
		\begin{align*}
			|v_3| &\geq \frac{\abs{a_1v_1 + a_2v_2}}{a^*(m-2)}\\
			&\geq \frac{|v_1| \cdot \exp (- C_4 \log(V) \cdot A)}
			{a^*(m-2)}\\
			&\geq |v_1| \cdot \exp (- C_8 \log(V) A)\cdot \exp(-dA)\\
			&= |v_1| \cdot \exp (- C_9 \log(V) A)\\
		\end{align*}
		where $C_8$ and $C_9$ depend only on $m$ and the number field $K$. Taking logarithms yields the lemma for some effectively computable constant $C_7$.
	\end{proof}
	
	We close this section with two simple observations. Assume that $u_1+u_2+u_3=n$. For the rest of the paper we will write $U=\max_{i=1,2,3}\{h(u_i)\}$ and we will choose $u\in \{u_i^{(j)} \: : \: 1\leq i,j \leq 3\}$ such that
	$$|u|=\max\{|u_i^{(j)}|\: : \: 1\leq i,j \leq 3\}.$$
	First, we note the following.
	
	\begin{lemma}\label{lem:n-U-bound}
		Assume that $U<C$ for some $C\in \RR$, then $\log|n|\leq 3C+\log 3$.
	\end{lemma}
	
	\begin{proof}
		The bound for $\log |n|$ follows from Lemma \ref{lem-height} and the following simple computation
		$$\log|n|=h(n)=h(u_1+u_2+u_3)\leq h(u_1)+h(u_2)+h(u_3)+\log 3\leq 3U+\log 3.$$
	\end{proof}
	
	The next lemma will also be applied several times in the following sections.
	
	\begin{lemma}\label{lem:all-large}
		Assume that there is a positive constant $C\in \RR$ such that for some index $i\in\{1,2,3\}$ and some fixed integer $k\geq 1$ the inequality
		$$\log|u_i^{(j)}|\geq \log |u|-C(\log U)^k$$
		holds for all $j=1,2,3$. Then there exists an effectively computable constant $\tilde C$ depending only on $C$ and $k$ such that
		$\log |n|\leq \tilde C$.
	\end{lemma}
	
	\begin{proof}
		First, we note that 
		$$U\leq h(u)\leq \frac 13 \sum_{i=1}^3 \log|u|=\log |u|.$$
		Due to the product formula, we have $\prod_j u_i^{(j)} = 1.$
		Taking logarithms, we get
		$$0=\frac 13 \sum_{j=1}^3 \log|u_i^{(j)}|\geq \log |u|-C(\log U)^k\geq U-C(\log U)^k. $$
		That is, we have $U<C(\log U)^k$ which implies $U<C'$ for some effectively computable constant $C'$ depending only on $C$ and $k$ (see e.g. \cite[Lemma B.1]{smart}). Hence, by an application of Lemma \ref{lem:n-U-bound} we obtain  $\log |n|\leq \tilde C$.
	\end{proof}
	
	\section{The case of vanishing sub sums}\label{sec:vanishing}
	
	As already explained in the introduction, we have to consider the system of unit equations \eqref{eq:sys-units}, which we can reformulate to get the three unit equations
	\begin{align}
		\label{eq-u12}
		u_1^{(1)}+u_2^{(1)}+u_3^{(1)}-u_1^{(2)}-u_2^{(2)}-u_3^{(2)}&=0,\\
		\label{eq-u13}
		u_1^{(1)}+u_2^{(1)}+u_3^{(1)}-u_1^{(3)}-u_2^{(3)}-u_3^{(3)}&=0,\\
		\label{eq-u23}
		u_1^{(2)}+u_2^{(2)}+u_3^{(2)}-u_1^{(3)}-u_2^{(3)}-u_3^{(3)}&=0
	\end{align}
	
	Throughout this section, we set
	$$u = \max_{j=1,2,3}\left\{ |u_1^{(j)}|, |u_2^{(j)}|, |u_3^{(j)}| \right\}$$
	and
	$$U = \max_{i=1,2,3}\left\{ h(u_i) \right\}.$$
	
	To apply Lemma \ref{lem-v3islarge} we have to show that no two term sub sum of any of the equations \eqref{eq-u12}, \eqref{eq-u13} or \eqref{eq-u23} vanishes. 
	
	\begin{lemma}\label{lem:no-vanish}
		If a two term sub sum of any of the equations \eqref{eq-u12}, \eqref{eq-u13} or \eqref{eq-u23} vanishes, then Theorem \ref{th:main} holds.
	\end{lemma}
	
	\begin{proof}
		If a two term sub sum vanishes, then we can assume without loss of generality (by simply reordering the units and/or conjugates) that one of the three cases holds:
		\begin{enumerate}[label=(\roman*)]
			\item $u_{1}^{(1)}+u_{2}^{(1)}=0$,
			\item $u_1^{(1)}-u_1^{(2)}=0$,
			\item $u_1^{(1)}-u_2^{(2)}=0$.
		\end{enumerate}
		
		\textbf{Case i.} In the first case we get $n=u_3^{(1)}$ and since the only rational units are $\pm 1$, we get $n=\pm 1$ and clearly Theorem \ref{th:main} holds.
		
		\textbf{Case ii.} If $u_1^{(1)}-u_1^{(2)}=0$, then $\sigma(u_1)=u_1$ and we deduce that $u_1=\pm 1$, thus $u_2+u_3 = n \mp 1$. 
		According to results due to Brindza and Gy\H{o}ry \cite[Theorem 3]{Brindza:1990} or Visser and the third author \cite{Visser:2026}, we deduce that $|n\mp 1|$ is bounded by an effectively  computable constant, thus Theorem \ref{th:main} holds.
		
		\textbf{Case iii.} Finally, we consider the case that $u_1^{(1)}-u_2^{(2)}=0$. In this case we have that $u_1^{(1)}=u_2^{(2)}$, $u_1^{(2)}=u_2^{(3)}$ and
		$u_1^{(3)}=u_2^{(1)}$. 
		Inserting these relations into the unit equations \eqref{eq-u12} and \eqref{eq-u13} and eliminating all occurrences of $u_1$, we obtain the system of unit equations
		\begin{equation}\label{eq:red-sys}
			\begin{split}
				u_2^{(1)}+u_3^{(1)}-u_2^{(3)}-u_3^{(2)}&=0,\\
				u_2^{(2)}+u_3^{(1)}-u_2^{(3)}-u_3^{(3)}&=0.
			\end{split}
		\end{equation}
		Let us assume for the moment that no sub sum in \eqref{eq:red-sys} vanishes. 
		We set
		$$\tilde u=\max_{j=1,2,3}\{|u_2^{(j)}|,|u_3^{(j)}|\}.$$ 
		Note that we actually have $|\tilde u|=|u|$.
		By renumbering and/or taking conjugates we may assume that either $|u_3^{(1)}|$ or $|u_2^{(1)}|$ is the minimum of the absolute values of the units involved in \eqref{eq:red-sys}. 
		
		Let us first assume that $|u_3^{(1)}|$ is the minimum. 
		Further, we assume that $\tilde u$ is contained in the first equation of \eqref{eq:red-sys}.
		Then applying Lemma \ref{lem-v3islarge} to the first equation of \eqref{eq:red-sys} with $A=1$ yields
		$$\log |u_2^{(1)}|,\log |u_2^{(3)}|\geq \log|\tilde u|-C_7 \log U.$$
		Since $u_2^{(3)}$ also appears in the second equation of \eqref{eq:red-sys}, we get (by another application of Lemma \ref{lem-v3islarge}) that
		$$\log |u_2^{(2)}|\geq \log|\tilde u|- 2 C_7 \log U.$$
		If $\tilde u$ is in the second equation of \eqref{eq:red-sys} we can use similar arguments.
		We get
		$$\log|u_2^{(i)}|\geq \log|u|-2C_7\log U$$
		for $i=1,2,3$, hence by Lemma \ref{lem:all-large} we have $\log |n|<C_{10}$.
		
		Let us consider now the case that $|u_2^{(1)}|$ is the minimum. 
		By Lemma \ref{lem-v3islarge} applied to the first equation of \eqref{eq:red-sys} we deduce that 
		\begin{equation}\label{eq:bounds-for-u-I}
			\log|u|=\log|\tilde u|\geq \log|u_3^{(1)}|,\log|u_2^{(3)}|,\log|u_3^{(2)}|\geq \log |u| - C_7 \log U.
		\end{equation}      
		
		If we assume that also $\log |u_3^{(3)}|\geq \log |u| - 2C_7 \log X$ holds, Lemma \ref{lem:all-large} implies a bound for $\log |n|$. 
		
		Therefore we assume $\log |u_3^{(3)}| < \log |u| - 2C_7 \log X$.
		An application of \ref{lem-v3islarge} to the second equation of
		\eqref{eq:red-sys} yields
		\begin{equation}\label{eq:bounds-for-u-II}
			\log |u|\ge\log |u_2^{(2)}|,\log |u_3^{(1)}|,\log |u_2^{(3)}|\geq \log|u|- 2 C_7 \log U.
		\end{equation}
		
		Combining \eqref{eq:bounds-for-u-I} and \eqref{eq:bounds-for-u-II} we obtain 
		$$\exp(2 C_7\log U)\geq \left| \frac{u_2^{(2)}}{u_3^{(1)}}\right|\geq \exp(-2 C_7\log U) $$
		and 
		$$\exp(2 C_7\log U)\geq \left| \frac{u_2^{(3)}}{u_3^{(2)}}\right|\geq \exp(-2 C_7\log U).$$
		By the product formula applied to $\frac{u_2^{(2)}}{u_3^{(1)}}$
		we obtain that 
		$$\exp(4C_7\log U)\geq \left| \frac{u_2^{(1)}}{u_3^{(3)}}\right|\geq \exp(-4C_7\log U).$$
		That is, for $a=a^{(1)}=\frac{u_2^{(2)}}{u_3^{(1)}}$ we have the upper bound $h(a)\leq \frac 83 C_7\log U$.
		
		Inserting $a^{(1)}u_3^{(1)}=u_2^{(2)}$ into the first equation of \eqref{eq:red-sys} we obtain 
		$$u_3^{(1)} - (1+a^{(2)})u_3^{(2)}+a^{(3)}u_3^{(3)}=0.$$
		
		An application of Lemma \ref{lem-v3islarge} with $A=\frac 83 C_{7}\log U+\log 2 \geq h(1+a)$ yields together with \eqref{eq:bounds-for-u-I} the inequality 
		\begin{align*}
			\log|u_3^{(i)}| &\geq \max_{i=1,2,3}\{\log|u_3^{(i)}|\}-C_{11}(\log U)^2\\
			&\geq \log |u| -C_{11}(\log U)^2-C_7\log U\geq \log |u|-C_{12}(\log U)^2
		\end{align*}
		for $i=1,2,3$. That is we have an upper bound for $\log|n|$ by Lemma \ref{lem:all-large}.
		
		We are left to discuss the case that a sub sum in \eqref{eq:red-sys} vanishes. 
		Again, by renaming the units and/or conjugates, we get down to three cases:
		\begin{itemize}
			\item $u_2^{(1)} + u_3^{(1)} = 0$, 
			\item $u_2^{(1)} - u_2^{(3)} = 0$,
			\item $u_2^{(1)} - u_3^{(2)} = 0$.
		\end{itemize}
		The first two cases are the same settings as the first two cases from above, hence Theorem \ref{th:main} holds.
		
		In the last case we note that by conjugation we get $u_2^{(1)} = u_3^{(2)}$,
		$u_2^{(2)} = u_3^{(3)}$ and $u_2^{(3)} = u_3^{(1)}$.
		Further, we previously assumed that $u_1^{(1)}=u_2^{(2)}$.
		We substitute and get
		$$u_1^{(1)}+u_2^{(1)}+u_3^{(1)} = u_2^{(2)}+u_2^{(1)}+u_2^{(3)} = \Trace_{K/\QQ}(u_2)=n,$$
		which is the second statement in Theorem \ref{th:main}.
	\end{proof}
	
	\begin{lemma}\label{lem-three-term-vanish}
		If a three term sub sum of any of the equations \eqref{eq-u12}, \eqref{eq-u13} or \eqref{eq-u23} vanishes, then Theorem \ref{th:main} holds.
	\end{lemma}
	
	\begin{proof}
		If a three term sub sum vanishes than without loss of generality one of the following cases may appear after rearranging the units and/or conjugates:
		\begin{enumerate}
			\item $u_1^{(1)}+u_2^{(1)}+u_3^{(1)}=0$ or
			\item $u_1^{(1)}+u_2^{(1)}-u_1^{(2)}=0$ or
			\item $u_1^{(1)}+u_2^{(1)}-u_3^{(2)}=0$.
		\end{enumerate}
		In the first case we have $n=0$, thus obviously Theorem \ref{th:main} holds. In the other two cases we obtain $u_1^{(2)}+u_3^{(1)}=n$ and $u_3^{(2)}+u_3^{(1)}=n$, respectively. Thus $n$ can be written as the sum of two units and Theorem \ref{th:main} holds due to results of Brindza and Gy\H{o}ry \cite{Brindza:1990} and Visser and the last author \cite{Visser:2026} respectively.
	\end{proof}
	
	Let us summerize the results of this section.
	
	\begin{prop}\label{prop:no-vanish}
		If any sub sum of any of the equations \eqref{eq-u12}, \eqref{eq-u13} or \eqref{eq-u23} vanishes, then Theorem \ref{th:main} holds.
	\end{prop}
	
	\section{Proof of Theorem \ref{th:main}}

	Due to Proposition \ref{prop:no-vanish} we may assume that no two term sub sum vanishes. 
	
	\begin{lemma}\label{lem:firstrow-large}
		Assume that {$|u_1^{(1)}|=\max_{i}\{|u_i^{(1)}|\}$ and}
		$$\log |u_2^{(1)}|,\log |u_3^{(1)}|\geq \log |u_1^{(1)}|-C_7\log U$$
		where $C_7$ is the constant from Lemma \ref{lem-v3islarge}. Then there exists an algebraic integer $a\in \ZZ_K$ with $h(a)< C_7 \log U$ and indices $i,j\in\{1,2,3\}$ with $i\neq j$ such that $u_i=au_j$.
	\end{lemma}
	
	\begin{proof}
		We consider the $S$-unit equation \eqref{eq-u23}. 
		Let $\tilde u$ be such that 
		$$|\tilde u|=\max_{i=1,2,3}\{|u_i^{(2)}|,|u_i^{(3)}|\}.$$
		Then at least three pairs $(i,\ell)\in \{1,2,3\}\times \{2,3\}$ 
		satisfy
		\begin{equation}\label{eq:tildeu-bound}
			\log |u_i^{(\ell)}|\geq \log |\tilde u|-C_7 \log U.
		\end{equation}
		Without loss of generality we may assume that for $\ell=2$ there are two indices $i,j$ such that $(i,2)$ and $(j,2)$ satisfy Inequality \eqref{eq:tildeu-bound}.
		
		Therefore we have 
		\begin{align*}
			\left|\log|u_i^{(1)}|-\log|u_j^{(1)}| \right|&\leq C_7 \log U \qquad \text{and}\\
			\left|\log|u_i^{(2)}|-\log|u_j^{(2)}| \right|&\leq C_7 \log U .
		\end{align*}
		By the product formula we also obtain
		$$\left|\log|u_i^{(3)}|-\log|u_j^{(3)}| \right|\leq 2C_7 \log U.$$
		That is, 
		$$\left|\log\left|\frac{u_i^{(\ell)}}{u_j^{(\ell)}}\right|\right|\leq 2C_7 \log U  \qquad \text{for $\ell=1,2,3$}$$
		and hence with $a=u_i/u_j$ we have found an algebraic integer $a$ with 
		$$h(a)\leq 2 C_7 \log U.$$ 
	\end{proof}
	
	Let us further study the case that 
	$$\log |u_2^{(1)}|,\log |u_3^{(1)}|\geq \log |u_1^{(1)}|-C_7\log U.$$
	Due to Lemma \ref{lem:firstrow-large}, we may assume that $u_1=au_2$ with $h(a)\leq C_7\log U$. 
	Without loss of generality, we may also assume that $|a|\geq 1$, otherwise we write $u_2 = a^{-1} u_1$ and exchange the roles of $u_1$ and $u_2$.
	That is,
	$$n=u_1^{(1)}+u_2^{(1)}+u_3^{(1)}=u_3^{(1)}+u_2^{(1)}(1+a^{(1)})=v_1+bv_2$$
	with $b=1+a$ and $h(b)=h(1+a)\leq C_7 \log U +\log 2<C_{13} \log U$ and with $v_1=u_3^{(1)}$ and $v_2=u_2^{(1)}$. We also want to emphasise that $b=0$ can be excluded, since $b=0$ implies that $n = v_1=u_3^{(1)}$, thus $n=\pm1$ and Theorem \ref{th:main} holds. 
	The next lemma will resolve the case that $n=v_1+bv_2$.
	
	\begin{lemma}\label{lem:two-units-dependence}
		Let $K/\QQ$ be a cubic Galois extension.
		Assume that $n=u_1+u_2+u_3$ with $n\in \ZZ$ and $u_1,u_2,u_3\in U_K$.
		Further, assume that $u_1 = a u_2$ for a non-zero algebraic integer $a$ 
		with $h(a)\leq C(\log U)^k$ for some positive effective computable constant $C$ and positive integer $k$. Then Theorem \ref{th:main} holds.
	\end{lemma}
	
	\begin{proof}
		Using the notations given above we have $n=v_1+bv_2$ with $v_1=u_3$, $v_2=u_2$ and $b=1+a$. Therefore, the Diophantine equations \eqref{eq-u12}, \eqref{eq-u13} and \eqref{eq-u23} can be written as
		\begin{align}
			\label{eq-v12}
			v_1^{(1)}+b^{(1)}v_2^{(1)}-v_1^{(2)}-b^{(2)}v_2^{(2)}&=0,\\
			v_1^{(1)}+b^{(1)}v_2^{(1)}-v_1^{(3)}-b^{(3)}v_2^{(3)}&=0,\label{eq-v13}
			\\
			v_1^{(2)}+b^{(2)}v_2^{(2)}-v_1^{(3)}-b^{(3)}v_2^{(3)}&=0.\label{eq-v23}	
		\end{align}
		Note that due to Proposition \ref{prop:no-vanish} no sub sum in Equations \eqref{eq-u12}, \eqref{eq-u13} and \eqref{eq-u23} vanishes, thus also no sub sum in Equations \eqref{eq-v12}, \eqref{eq-v13} and \eqref{eq-v23} vanishes. 
		Therefore, we may assume that no two term subsum vanishes. Let $v\in U_K$ be such that
		$$|v|=\max_{i=1,2,3}\{|v_1^{(i)}|,|v_2^{(i)}|\}\geq \abs{\frac{u}{a}}.$$
		Together with the assumption in the lemma we get
		\begin{equation}\label{eq-rel-u-v}
			\log |v|\geq \log |u|- 3 h(a) \geq \log |u|-C(\log U)^k .
		\end{equation}
		
		Further, we have $$h(b) = h(1+a) \leq C (\log U)^k + \log 2.$$
		
		From Lemma \ref{lem:all-large}, we know that if we have $i\in\{1,2\}$ such that for some constants $C,k$
		$$\log |v_i^{(j)}| > \log|u|- C (\log U)^k$$
		holds for all three $j=1,2,3$, we get an effectively computable bound for $\log|n|$.
		
		With the above inequalities, we see that this is fulfilled when 
		$$\log  |v_i^{(j)}| > \log |v| - C_{15} \log U h(b).$$
		
		Therefore, we may assume without loss of generality that
		\begin{equation}\label{eq:v1-small}
			\log |v_1^{(1)}|< \log |v|- C_{15}\log U h(b)
		\end{equation}
		or
		\begin{equation}\label{eq:v2-small}
			\log |v_2^{(1)}|< \log |v|- C_{15}\log U h(b).
		\end{equation}
		
		Assume that \eqref{eq:v1-small} holds and assume that $v=v_i^{(j)}$ for some indices $i\in\{1,2\},j\in\{1,2,3\}$. 
		Then by Lemma \ref{lem-v3islarge} applied to \eqref{eq-v12} in case $j=1$ or $j=2$ and applied to \eqref{eq-v13} in case $j=3$ we deduce $\log|v_2^{(1)}|>\log |v|-C_7\log U h(b)$. 
		Now an application of Lemma \ref{lem-v3islarge} to \eqref{eq-v13} and \eqref{eq-v12} yields
		$$\log|v_2^{(\ell)}|\geq \log |v_2^{(1)}|-C_7\log U h(b)\geq \log |v|-2C_7\log U h(b)$$
		for $\ell=1,2,3$. 
		
		That is, we have an upper bound for $\log |n|$ due to Lemma \ref{lem:all-large}.
		
		Assuming that \eqref{eq:v2-small} holds and exchanging the roles of $v_1$ and $v_2$  the same proof also yields an upper bound for $\log|n|$ in this case.
	\end{proof}
	
	Let us assume that $|u_1^{(1)}|$ is maximal. Further, without loss of generality, we may assume that 
	$$\log |u_3^{(1)}|<\log |u_1^{(1)}|-C_7\log U,$$
	since otherwise we are finished by Lemma \ref{lem:all-large}. Let $\tilde u$ be such that 
	$$|\tilde u|=\max_{i=1,2,3}\{|u_i^{(2)}|,|u_i^{(3)}|\}.$$
	Considering the equations \eqref{eq-u12} and \eqref{eq-u13} and applying Lemma \ref{lem-v3islarge} we obtain that 
	$$\log|\tilde u|\geq \log|u_1^{(1)}|-C_7\log U$$
	and by an application of Lemma \ref{lem-v3islarge} to \eqref{eq-u23} we obtain that at least three units $v$ out of
	$$\{u_i^{(j)}\: : \: i=1,2,3 \;\text{and}\; j=2,3 \}$$
	satisfy
	\begin{equation}\label{eq:5-large}
		\log |v|\geq \log|\tilde u|-C_7\log U\geq \log |u|-2 C_7\log U.
	\end{equation}
	In case that $u_2^{(1)}$ satisfies \eqref{eq:5-large} as well, we have five units that fulfill this equation.
	
	We consider the case that $u_2^{(1)}$ does not satisfy \eqref{eq:5-large}. 
	Since in both \eqref{eq-u12} and \eqref{eq-u13}, we need three units that satisfy \eqref{eq:5-large}, we deduce that 
	at least two units $v$ out of
	$$\{u_i^{(2)}\: : \: i=1,2,3\}$$
	and at least two units $v$ out of
	$$\{u_i^{(3)}\: : \: i=1,2,3\}$$
	satisfy \eqref{eq:5-large}.
	
	Altogether we have for both cases that at least five units $v$ out of 
	$$\{u_i^{(j)}\: : \: i=1,2,3 \;\text{and}\; j=1,2,3 \}$$
	satisfy \eqref{eq:5-large}.
	
	By the pigeon hole principle there exist indices $I,J,i_1,i_2,j_1,j_2\in\{1,2,3\}$, with $I\neq J$, $i_1\neq i_2$ and $j_1\neq j_2$ such that $u_I^{(i_1)},u_I^{(i_2)}$ and $u_J^{(j_1)},u_J^{(j_2)}$ satisfy \eqref{eq:5-large}. By dropping the assumption that $|u_1^{(1)}|$ is maximal we may assume that $I=1$ and $J=2$ and that one of the two following cases holds:
	
	\begin{description}
		\item[Case A] $i_1=j_1=1$ and $i_2=j_2=2$ or
		\item[Case B] $i_1=j_1=1$, $i_2=2$ and $j_2=3$.
	\end{description}
	
	Let us consider Case A. In this case we have
	$$
	\left|\log|u_1^{(i)}|-\log|u_2^{(i)}| \right|<2C_7\log U\qquad \text{for $i=1,2$}.
	$$
	And similarly as in the proof of Lemma \ref{lem:firstrow-large} we deduce that
	$u_1/u_2=a$ with $h(a)\leq 2C_7 \log U$. Thus Theorem \ref{th:main} holds due to Lemma \ref{lem:two-units-dependence}.
	
	We are left with Case B. In this case we have
	\begin{align*}
		\left|\log|u_1^{(2)}|-\log|u_2^{(1)}| \right|&\leq 2C_7\log U\qquad \text{and}\\
		\left|\log|u_1^{(1)}|-\log|u_2^{(3)}| \right|&\leq 2C_7\log U
	\end{align*}
	and by the product formula we also have
	$$\left|\log|u_1^{(3)}|-\log|u_2^{(2)}| \right|\leq 4C_7\log U.$$
	Since by our assumption that $K/\QQ$ is cubic and Galois we have that
	$a=u_1^{(1)}/u_2^{(3)}\in K$ and since the conjugates of $a$ are
	$a^{(1)}=u_1^{(1)}/u_2^{(3)}$, $a^{(2)}=u_1^{(2)}/u_2^{(1)}$ and $a^{(3)}=u_1^{(3)}/u_2^{(2)}$ we have
	$h(a)<4 C_7\log U$. We substitute these relations between $u_1$ and $u_2$ into \eqref{eq-u12}, \eqref{eq-u13} and \eqref{eq-u23} and obtain the new system
	\begin{align}
		(1-a^{(2)})u_2^{(1)}-u_2^{(2)}+a^{(1)}u_2^{(3)}+u_3^{(1)}-u_3^{(2)}&=0 \label{eq-red-I}\\
		u_2^{(1)}-a^{(3)}u_2^{(2)}+(a^{(1)}-1)u_2^{(3)}+u_3^{(1)}-u_3^{(3)}&=0 \label{eq-red-II}\\
		a^{(2)}u_2^{(1)}+(1-a^{(3)})u_2^{(2)}-u_2^{(3)}+u_3^{(2)}-u_3^{(3)}&=0 \label{eq-red-III}
	\end{align}
	
	Let us choose $\tilde u\in U_K$ such that
	$$|\tilde u|=\max_{i=1,2,3}\{|u_2^{(i)}|,|u_3^{(i)}|\}.$$
	We note that since $h(u_1^{(1)})=h(a^{(1)}u_2^{(3)})$ we have $\max\{h(u_2),h(u_3)\}\geq U-h(a)$ and therefore 
	$$\log|\tilde u|\geq \log |u|-4 C_7 \log U.$$
	Moreover, note that $A:=\max\{1,h(a),h(a\pm 1)\}<C_{13}\log U$ holds.
	
	By assumption we have that \eqref{eq:5-large} holds for $u_2^{(1)}$ and $u_2^{(3)}$.
	Using Lemma \ref{lem:all-large}, we see that if this holds for all three embeddings, i.e. for $\log|u_2^{(i)}|$
	for $i=1,2,3$, then Theorem \ref{th:main} holds.
	
	Therefore we may assume that there are exactly two indices $i_1,i_2\in \{1,2,3\}$ such that
	\begin{equation}\label{eq:bound-u2}
		\log|u_2^{(i)}|\geq \log |\tilde u| -C_7\log U \log A>\log|u|-C_{16} (\log U)^2
	\end{equation}
	holds for $i=i_1,i_2$.
	
	In each equation \eqref{eq-red-I}, \eqref{eq-red-II}, \eqref{eq-red-III}, we have at least three units $v$ that fulfil
	\begin{equation}
		\log |v| > \log |u| - C_7 \log U \log A.
	\end{equation}
	Each of the three equations \eqref{eq-red-I}, \eqref{eq-red-II} and \eqref{eq-red-III} contains only two embeddings of $u_3$
	and we have seen that \eqref{eq:bound-u2} is only fulfilled for exactly two indices $i=i_1,i_2.$
	Therefore there are at least two indices $j_1,j_2\in \{1,2,3\}$ such that
	\begin{equation}\label{eq:bound-u3}
		\log|u_3^{(j)}|\geq \log |u| -C_7\log U \log A>\log|u|-C_{16} (\log U)^2
	\end{equation}
	holds for $j=j_1,j_2$.
	If we assume that \eqref{eq:bound-u3} holds for $j=1,2,3,$ we can apply Lemma \ref{lem:all-large} and we get a bound for $\log |n|$, i.e. Theorem \ref{th:main} holds.
	Therefore, we continue assuming that \eqref{eq:bound-u3} holds for exactly two indices $j=j_1,j_2$.
	
	Without loss of generality we may assume that one of the following two cases holds:
	\begin{description}
		\item[Case I] $i_1=j_1=1$ and $i_2=j_2=2$ or
		\item[Case II] $i_1=1$, $i_2=2$ and $j_1=1$, $j_2=3$.
	\end{description}
	Note that Case I is closely related to Case A stated above and similarly as in Case A we conclude that $u_2=bu_3$ with $h(b)\leq C_{16} (\log U)^2$. That is by Lemma \ref{lem:two-units-dependence} we deduce that Theorem \ref{th:main} holds.
	
	If Case II holds we deduce similar as in Case B stated above that 
	$b^{(1)}=u_2^{(1)}/u_3^{(3)}\in K$ for some $b$ with $h(b)<C_{17}(\log U)^2$. Inserting this into \eqref{eq-red-I} and eliminating $u_2$ we obtain
	$$c_1u_3^{(1)}+c_2u_3^{(2)}+c_3u_3^{(3)}=0$$
	for some $c_1,c_2,c_3\in K$ with $h(c_i)\leq C_{18}(\log U)^2$.
	Let us note that due to \eqref{eq:bound-u3} we have
	$$\max_{i=1,2,3}\{\log |u_3^{(i)}|\}\geq \log |u|-C_{16}(\log U)^2$$
	and by an application of Lemma \ref{lem-v3islarge} we deduce that
	\begin{align*}
		\log |u_3^{(i)}|&\geq  \max_{i=1,2,3}\{\log |u_3^{(i)}|\}-C_7\log U \max_{i=1,2,3}\{h(c_i)\}\\
		&\geq \log |u|-C_{16}(\log U)^2-C_{19}(\log U)^3\\
		&\geq \log |u|-C_{20}(\log U)^3
	\end{align*}
	for $i=1,2,3$. Hence we have by Lemma \ref{lem:all-large} a bound for $\log |n|$ which finally proves Theorem \ref{th:main}.
	
	\bibliographystyle{elsarticle-num}
	\bibliography{bibtex.bib}

@Article{matveev,
 Author = {Matveev, E. M.},
 Title = {An explicit lower bound for a homogeneous rational linear form in logarithms of algebraic numbers. {II}},
 FJournal = {Izvestiya: Mathematics},
 Journal = {Izv. Math.},
 ISSN = {1064-5632},
 Volume = {64},
 Number = {6},
 Pages = {1217--1269},
 Year = {2000},
 Language = {English},
 DOI = {10.1070/IM2000v064n06ABEH000314},
 zbMATH = {1681693},
 Zbl = {1013.11043}
}

@Book{smart,
 Author = {Smart, Nigel P.},
 Title = {The algorithmic resolution of {Diophantine} equations},
 FSeries = {London Mathematical Society Student Texts},
 Series = {Lond. Math. Soc. Stud. Texts},
 ISSN = {0963-1631},
 Volume = {41},
 ISBN = {0-521-64633-2; 0-521-64156-X},
 Year = {1998},
 Publisher = {Cambridge: Cambridge University Press},
 Language = {English},
 zbMATH = {1200746},
 Zbl = {0907.11001}
}

@Book{waldschmidt-dioph-approx,
 Author = {Waldschmidt, Michel},
 Title = {Diophantine approximation on linear algebraic groups. {Transcendence} properties of the exponential function in several variables},
 FSeries = {Grundlehren der Mathematischen Wissenschaften},
 Series = {Grundlehren Math. Wiss.},
 ISSN = {0072-7830},
 Volume = {326},
 ISBN = {3-540-66785-7},
 Year = {2000},
 Publisher = {Berlin: Springer},
 Language = {English},
 zbMATH = {1467843},
 Zbl = {0944.11024}
}

@article{jarden-narkiewicz,
 author = {Jarden, Moshe and Narkiewicz, W{\l}adys{\l}aw},
 title = {On sums of units},
 fjournal = {Monatshefte f{\"u}r Mathematik},
 journal = {Monatsh. Math.},
 issn = {0026-9255},
 volume = {150},
 number = {4},
 pages = {327--332},
 year = {2007},
 language = {English},
 doi = {10.1007/s00605-006-0402-z},
 zbMATH = {5199738},
 Zbl = {1121.12002}
}

@article {Nagell:1969,
    AUTHOR = {Nagell, Trygve},
     TITLE = {Sur un type particulier d'unit\'es alg\'ebriques},
   JOURNAL = {Ark. Mat.},
  FJOURNAL = {Arkiv f\"or Matematik},
    VOLUME = {8},
      YEAR = {1969},
     PAGES = {163--184},
      ISSN = {0004-2080,1871-2487},
   MRCLASS = {12.50},
  MRNUMBER = {268165},
MRREVIEWER = {B.\ Stolt},
       DOI = {10.1007/BF02589556},
       URL = {https://doi.org/10.1007/BF02589556},
}

@article {Tinkova:2026,
    AUTHOR = {Tinkov\'a, Magdal\'ena and Visser, Robin and Yatsyna, Pavlo},
     TITLE = {Sums of two units in number fields},
   JOURNAL = {Math. Z.},
  FJOURNAL = {Mathematische Zeitschrift},
    VOLUME = {312},
      YEAR = {2026},
    NUMBER = {2},
     PAGES = {Paper No. 39, 21},
      ISSN = {0025-5874,1432-1823},
   MRCLASS = {11D61 (11J87 11R16 11R27)},
  MRNUMBER = {5013415},
MRREVIEWER = {Clemens\ Fuchs},
       DOI = {10.1007/s00209-025-03919-z},
       URL = {https://doi.org/10.1007/s00209-025-03919-z},
}

@article{Brindza:1990,
 author = {Brindza, B. and Gy{\H{o}}ry, K.},
 title = {On unit equations with rational coefficients},
 fjournal = {Acta Arithmetica},
 journal = {Acta Arith.},
 issn = {0065-1036},
 volume = {53},
 number = {4},
 pages = {367--388},
 year = {1990},
 language = {English},
 doi = {10.4064/aa-53-4-367-388},
 url = {https://eudml.org/doc/206229},
 zbMATH = {4156525},
 Zbl = {0705.11014}
}

@misc{Visser:2026,
      title={On integers that are representable as the sum of two units}, 
      author={Robin Visser and Volker Ziegler},
      year={2026},
      eprint={2608.15903},
      archivePrefix={arXiv},
      primaryClass={math.NT},
      note={available at \url{https://arxiv.org/abs/2608.15903}}, 
}

@article {Bajpai:2024,
    AUTHOR = {Bajpai, Prajeet and Bennett, Michael A.},
     TITLE = {Effective {$S$}-unit equations beyond three terms: {N}ewman's
              conjecture},
   JOURNAL = {Acta Arith.},
  FJOURNAL = {Acta Arithmetica},
    VOLUME = {214},
      YEAR = {2024},
     PAGES = {421--458},
      ISSN = {0065-1036,1730-6264},
   MRCLASS = {11D61 (11D45 11J86)},
  MRNUMBER = {4772297},
MRREVIEWER = {A.\ Peth\H o},
       DOI = {10.4064/aa230725-14-9},
       URL = {https://doi.org/10.4064/aa230725-14-9},
}

\end{document}